\documentclass[12pt,amscd]{amsart}
\usepackage[all]{xy}
\usepackage{graphicx,tikz-cd}
\usepackage{amsmath,amsxtra,amssymb,latexsym, amscd,amsthm}
\usepackage{indentfirst}
\usepackage[mathscr]{eucal}
\usepackage[pagebackref=true]{hyperref}

\newtheorem{thm}{Theorem}[section]
\newtheorem{cor}[thm]{Corollary}
\newtheorem{lem}[thm]{Lemma}

\theoremstyle{definition}

\newtheorem{rem}[thm]{Remark}

\numberwithin{equation}{section}

\begin{document}

\title{Universal unimodality of independence polynomials of coronas of graphs}

\author[My Hanh Pham]{My Hanh Pham}
\address{Faculty of Education, An Giang University\\Vietnam National University Ho Chi Minh City\\ Long Xuyen, An Giang, Vietnam}
\email{pmhanh@agu.edu.vn}

\author{Thanh Vu}
\address{Institute of Mathematics, VAST, 18 Hoang Quoc Viet, Hanoi, Vietnam}
\email{vuqthanh@gmail.com}


\date{}

\commby{}

\begin{abstract}
   Levit and Mandrescu \cite{LM2} proved that the independence polynomial of the corona graph $G \circ H$ is unimodal for every graph $G$ when $H = K_p - e$ for some $p \ge 2$ and some edge $e$ of $K_p$. We prove the converse of this result: namely, if the independence polynomial of the corona graph $G \circ H$ is unimodal for every graph $G$, then $H$ is isomorphic to $K_p - e$ for some $p \ge 2$ and some edge $e$ of $K_p$.
\end{abstract}

\maketitle

\section{Introduction}
\label{sect_intro}

Let $G$ be a finite simple graph. A subset $S\subseteq V(G)$ is called
an \emph{independent set} if no two vertices of $S$ are adjacent in
$G$. The maximum cardinality of an independent set in $G$ is called
the \emph{independence number} of $G$ and is denoted by $\alpha(G)$.
For each integer $k$ with $0\leq k\leq \alpha(G)$, let $s_k(G)$
denote the number of independent sets of cardinality $k$ in $G$.
The polynomial
\[
    I(G;x)=\sum_{k=0}^{\alpha(G)}s_k(G)x^k
\]
is called the \emph{independence polynomial} of $G$. This polynomial
was introduced by Gutman and Harary \cite{GH} and has since been
extensively studied; see, for instance, \cite{AMSE,G,HL,LM1,Z}
and the references therein.

The sequence
\[
    \big(s_0(G),s_1(G),\ldots,s_{\alpha(G)}(G)\big)
\]
is called the \emph{independence sequence} of $G$. Alavi, Malde,
Schwenk, and Erd\H{o}s \cite{AMSE} showed that independence sequences
of arbitrary graphs can exhibit considerable variation, with very
few restrictions on their coefficient orderings. This suggests
investigating additional properties of independence sequences
under structural restrictions on the underlying graphs.
In particular, two natural classes that have attracted considerable
attention in this direction are forests and very well-covered graphs.

A finite sequence of nonnegative real numbers
$(a_0,a_1,\ldots,a_n)$ is called \emph{unimodal} if there exists
an index $m$ such that
\[
    a_0\leq a_1\leq\cdots\leq a_m
    \geq a_{m+1}\geq\cdots\geq a_n.
\]
A polynomial with nonnegative coefficients is called \emph{unimodal}
if its coefficient sequence is unimodal. The unimodality of independence polynomials has received
considerable attention. In particular, Chudnovsky and Seymour
\cite{CS} proved that the independence polynomial of every
claw-free graph has only real zeros, and hence is unimodal.
More recently, unimodality has also been established for the
independence polynomials of forests \cite{LVZ}.

Recall that a graph $G$ with no isolated vertices is called
\emph{very well-covered} if every maximal independent set of
$G$ has cardinality $\alpha(G)=|V(G)|/2$. Levit and Mandrescu
conjectured that the independence polynomial of every
very well-covered graph is unimodal (see \cite{LM1,BC}).
A particularly natural family of very well-covered graphs
arises from the corona operation.

Let $G$ and $H$ be finite simple graphs. The \emph{corona} of
$G$ and $H$, denoted by $G\circ H$, is the graph obtained from
$G$ and $|V(G)|$ pairwise vertex-disjoint copies
$\{H_v:v\in V(G)\}$ of $H$ by joining each vertex $v\in V(G)$
to every vertex of the corresponding copy $H_v$, while retaining
all the original edges of $G$ and all the edges within each copy
of $H$. It is well known that $G\circ K_1$
is very well-covered for every finite simple graph $G$. In 2026, Lucas Baker announced
a counterexample consisting of a connected corona graph with
$4074$ vertices whose independence polynomial is not unimodal;
see \cite{McBee}. Thus, the unimodality of independence
polynomials does not hold for all very well-covered graphs.

On the other hand, replacing the attached leaf with two isolated vertices leads to a positive result: namely, for every finite simple graph $G$, the independence polynomial $I(G \circ 2K_1; x)$ is symmetric and unimodal \cite{Stevanovic}. Levit and Mandrescu \cite{LM3} established a more general result stating that if $H = K_p - e$, where $p \geq 2$ and $e$ is an edge of the complete graph $K_p$, then $I(G \circ H; x)$ is symmetric and unimodal for every finite simple graph $G$.

Further positive results have been obtained for coronas in which the attached graph is a complete graph. In particular, Hoang, Levit, Mandrescu, and Pham \cite{HLMP} proved the unimodality of $I(G \circ K_p; x)$ under the condition $p(p+1) \geq |V(G)|$. These results illustrate that the unimodality of independence polynomials of corona graphs depends delicately on the structure of the attached graph.

In this paper, we prove the converse of the result of Levit and Mandrescu \cite{LM3}. More precisely, we establish the following characterization.

\begin{thm}\label{thm_universal}
Let $H$ be a nonempty finite simple graph. The following conditions are equivalent:
\begin{enumerate}
    \item $I(G \circ H; x)$ is unimodal for every finite simple graph $G$;
    \item $H$ is isomorphic to $K_p - e$ for some integer $p \geq 2$ and some edge $e$ of $K_p$.
\end{enumerate}
\end{thm}

Let $Q(x)=I(H;x)$. The main idea of the proof is to show that
both conditions in Theorem~\ref{thm_universal} are equivalent to
the numerical condition
\(
Q'(1)=Q(1).
\)
When $Q'(1)\neq Q(1)$, we use the join operation together with
the formula for the independence polynomial of a corona graph
to reduce the problem to analyzing the unimodality of polynomials
of the form
\[
A(x)^m+B(x)^m-C(x)^m.
\]
By choosing an appropriate graph $G$, we show that such a
polynomial fails to be unimodal, thereby establishing the
desired converse.

\section{Independence polynomials of coronas of graphs}\label{sec_pre}

The following lemma is the main algebraic tool of the paper.
\begin{lem}\label{lem:criterion}
Let $A(x), B(x), C(x)$ be polynomials with nonnegative coefficients such that $A(1) = B(1) > C(1) > 0$ and $A'(1) \neq B'(1)$. Suppose that $F_m(x) = A(x)^m + B(x)^m - C(x)^m$ has nonnegative coefficients for every positive integer $m$. Then $F_m(x)$ is not unimodal for all sufficiently large $m$.
\end{lem}

\begin{proof}
Let $M = A(1) = B(1)$. Without loss of generality, we may assume that $A'(1) < B'(1)$. Choose a real number $\lambda$ such that
\[
\frac{A'(1)}{M} < \lambda < \frac{B'(1)}{M}.
\]
Then we have
\begin{align*}
    \left.\frac{d}{dx}\left(\frac{A(x)}{x^\lambda}\right)\right|_{x=1} &= A'(1) - \lambda A(1) < 0, \\
    \left.\frac{d}{dx}\left(\frac{B(x)}{x^\lambda}\right)\right|_{x=1} &= B'(1) - \lambda B(1) > 0.
\end{align*}
Hence, there exist real numbers $0 < s < 1 < t$ such that
\[
\rho = \max\left\{\frac{A(t)}{t^\lambda},\, \frac{B(s)}{s^\lambda},\, C(1)\right\} < M.
\]

Write
\begin{align*}
    A(x)^m &= \sum_{k \ge 0} a_{m,k} x^k, & B(x)^m &= \sum_{k \ge 0} b_{m,k} x^k, \\
    C(x)^m &= \sum_{k \ge 0} c_{m,k} x^k, & F_m(x) &= \sum_{k \ge 0} f_{m,k} x^k.
\end{align*}
Let $r = \lfloor m\lambda \rfloor$. By the nonnegativity of the coefficients and the inequalities $m\lambda - 1 < r \le m\lambda$, we obtain
\begin{align*}
    a_{m,r} \le \sum_{k \ge r} a_{m,k} \le t^{-r} \sum_{k \ge r} a_{m,k} t^k \le t^{-r} A(t)^m \le t \left(\frac{A(t)}{t^\lambda}\right)^m \le t \rho^m, \\
    b_{m,r} \le \sum_{k \le r} b_{m,k} \le s^{-r} \sum_{k \le r} b_{m,k} s^k \le s^{-r} B(s)^m \le \left(\frac{B(s)}{s^\lambda}\right)^m \le \rho^m.
\end{align*}
Hence, $f_{m,r} \le a_{m,r} + b_{m,r} \le (t+1)\rho^m$.

On the other hand,
\begin{align*}
    \sum_{k < r} f_{m,k} &= \sum_{k < r} a_{m,k} + \sum_{k < r} b_{m,k} - \sum_{k < r} c_{m,k} \\
    &\ge \sum_{k < r} a_{m,k} - \sum_{k \ge 0} c_{m,k} \\
    &= \sum_{k \ge 0} a_{m,k} - \sum_{k \ge r} a_{m,k} - C(1)^m \\
    &\ge M^m - t\rho^m - \rho^m = M^m - (t+1)\rho^m,
\end{align*}
and
\begin{align*}
    \sum_{k > r} f_{m,k} &= \sum_{k > r} a_{m,k} + \sum_{k > r} b_{m,k} - \sum_{k > r} c_{m,k} \\
    &\ge \sum_{k > r} b_{m,k} - \sum_{k \ge 0} c_{m,k} \\
    &= \sum_{k \ge 0} b_{m,k} - \sum_{k \le r} b_{m,k} - C(1)^m \\
    &\ge M^m - \rho^m - \rho^m = M^m - 2\rho^m.
\end{align*}
Let $D = \max\{\deg A,\, \deg B,\, \deg C\}$. Then $\deg F_m \le mD$. Since $\rho < M$, we have $\max\{t+1,\, 2\}\left(\frac{\rho}{M}\right)^m \to 0$ as $m \to \infty$; hence, for all sufficiently large $m$,
\[
\max\{t+1,\, 2\}\left(\frac{\rho}{M}\right)^m \le \frac{1}{2}.
\]
Therefore, letting $f_{m,i} = \max_{0 \le \alpha < r} f_{m,\alpha}$, for all sufficiently large $m$ we obtain
\[
f_{m,i} \ge \frac{M^m - (t+1)\rho^m}{mD} \ge \frac{M^m}{2mD} > (t+1)\rho^m \ge f_{m,r}.
\]
Similarly, letting $f_{m,j} = \max_{\alpha > r} f_{m,\alpha}$, there exists an index $j > r$ such that $f_{m,j} > f_{m,r}$ for all sufficiently large $m$. Thus, $F_m(x)$ is not unimodal.
\end{proof}

We fix the following notation: $K_m$ denotes the complete graph on $m$ vertices, and for a graph $G$ and a positive integer $m$, $mG$ denotes the disjoint union of $m$ copies of $G$. When $e$ is an edge of $G$, $G - e$ denotes the subgraph of $G$ obtained by deleting the edge $e$. For two vertex-disjoint graphs $G$ and $H$, their \emph{join}, denoted by $G \vee H$, is the graph with vertex set $V(G) \cup V(H)$ and edge set
\[
E(G \vee H)
=
E(G) \cup E(H) \cup
\big\{\{u,v\} : u \in V(G),\ v \in V(H)\big\}.
\]
In other words, $G \vee H$ is obtained from the disjoint union of $G$ and $H$ by adding all possible edges between $V(G)$ and $V(H)$.

We recall the following standard identities for independence polynomials.

\begin{lem}\label{lem:techn}\cite{GH}
The following assertions hold:
\begin{enumerate}
    \item If $G_1$ and $G_2$ are vertex-disjoint graphs, then
    \[
    I(G_1 \sqcup G_2; x)
    =
    I(G_1; x)I(G_2; x).
    \]

    \item If $G$ and $H$ are graphs with $|V(G)| = n$, then
    \[
    I(G \circ H; x)
    =
    I(H; x)^n
    I\left(G; \frac{x}{I(H; x)}\right),
    \]
    where $G \circ H$ denotes the corona of $G$ and $H$.
\end{enumerate}
\end{lem}

\begin{lem}\label{lem:join}\cite{LM4}
Let \(G\) and \(H\) be vertex-disjoint finite simple graphs.
Then
\[
I(G\vee H;x)
=
I(G;x)+I(H;x)-1.
\]
\end{lem}

\begin{lem}\label{lem:simple_formula}
Let $H$ be a simple graph, and let $Q(x) = I(H; x)$ be the independence polynomial of $H$. For all positive integers $m$ and $q$, let $G_{m,q} = (2m K_q) \vee (m K_{3q})$. Then
\[
I(G_{m,q} \circ H; x) = A(x)^m + B(x)^m - C(x)^m,
\]
where
\[
A(x) = Q(x)^{5q-2}(Q(x) + qx)^2, \qquad B(x) = Q(x)^{5q-1}(Q(x) + 3qx), \qquad C(x) = Q(x)^{5q}.
\]
\end{lem}

\begin{proof}
By Lemmas~\ref{lem:techn} and~\ref{lem:join}, together with the identity $I(K_q; x) = 1 + qx$, we obtain
\[
I(G_{m,q}; x) = (1 + qx)^{2m} + (1 + 3qx)^m - 1.
\]
Note also that $|V(G_{m,q})| = 2m \cdot q + m \cdot 3q = 5qm$. Applying Lemma~\ref{lem:techn} therefore gives
\begin{align*}
    I(G_{m,q} \circ H; x) &= Q(x)^{5qm}\left(1 + \frac{qx}{Q(x)}\right)^{2m} + Q(x)^{5qm}\left(1 + \frac{3qx}{Q(x)}\right)^m - Q(x)^{5qm} \\
    &= Q(x)^{5qm-2m}(Q(x) + qx)^{2m} + Q(x)^{5qm-m}(Q(x) + 3qx)^m - Q(x)^{5qm} \\
    &= A(x)^m + B(x)^m - C(x)^m.
\end{align*}
The conclusion follows.
\end{proof}

We now have a simple characterization of graphs of the form $K_p - e$.
\begin{lem}\label{lem:characterization_e}
Let $H$ be a simple graph, and let $Q(x) = I(H; x)$ be the independence polynomial of $H$. Then $H \cong K_p - e$ for some integer $p \ge 2$ and some edge $e$ of $K_p$ if and only if $Q'(1) = Q(1)$.
\end{lem}
\begin{proof}
Let $\alpha = \alpha(H)$ and write $Q(x) = \sum_{i=0}^\alpha s_i x^i$. Then
\[
Q'(1) - Q(1) = -1 + s_2 + 2s_3 + \cdots + (\alpha - 1)s_\alpha.
\]
Hence, $Q'(1) = Q(1)$ if and only if $s_2 = 1$ and $s_k = 0$ for all $k \ge 3$. Since $s_i$ counts the independent sets of $H$ of size $i$, this holds if and only if $H$ has a unique independent set of size $2$ and no independent sets of size at least $3$---that is, $H \cong K_p - e$ for some integer $p \ge 2$ and some edge $e$ of $K_p$.
\end{proof}

We are now ready to prove the main theorem.
\begin{proof}[Proof of Theorem~\ref{thm_universal}]
The implication $(2) \implies (1)$ is known from the work of Levit and Mandrescu~\cite{LM2,Z}. It remains to prove that if $H$ is a nonempty graph not isomorphic to $K_p - e$ for any integer $p \ge 2$ and any edge $e$ of $K_p$, then there exists a graph $G$ such that $I(G \circ H; x)$ is not unimodal.

Let $Q(x) = I(H; x)$. By Lemma~\ref{lem:characterization_e}, we have $Q'(1) \neq Q(1)$. Set $q = Q(1)$ and $G_m = (2m K_q) \vee (m K_{3q})$, and write $F_m(x) = I(G_m \circ H; x)$. By Lemma~\ref{lem:simple_formula}, we have $F_m(x) = A(x)^m + B(x)^m - C(x)^m$, where
\[
A(x) = Q(x)^{5q-2}(Q(x) + qx)^2, \qquad B(x) = Q(x)^{5q-1}(Q(x) + 3qx), \qquad C(x) = Q(x)^{5q}.
\]
Hence,
\[
A(1) = B(1) = 4q^{5q} > q^{5q} = C(1).
\]
Furthermore,
\[
A(x) - B(x) = Q(x)^{5q-2}\bigl[q^2 x^2 - qx Q(x)\bigr] = qx Q(x)^{5q-2}\bigl[qx - Q(x)\bigr].
\]
Differentiating at $x = 1$ and using $Q(1) = q$ yields
\[
A'(1) - B'(1) = q Q(1)^{5q-2}\bigl(q - Q'(1)\bigr) = q^{5q-1}\bigl(Q(1) - Q'(1)\bigr).
\]
Since $Q'(1) \neq Q(1)$, it follows that $A'(1) \neq B'(1)$. Therefore, Lemma~\ref{lem:criterion} applies and shows that $F_m(x)$ is not unimodal for all sufficiently large $m$. This completes the proof of the theorem.
\end{proof}

\begin{rem}
From the proof, we see that it suffices to assume that $I(G \circ H; x)$ is unimodal for all connected $P_4$-free graphs $G$; then $H$ must be isomorphic to $K_p - e$ for some integer $p \ge 2$ and some edge $e$ of $K_p$.
\end{rem}

Finally, as a consequence of Theorem~\ref{thm_universal}, we show that there is no graph $H$ for which $I(G \circ H; x)$ is log-concave for every graph $G$. Recall that a finite sequence of nonnegative real numbers $(a_0, a_1, \ldots, a_n)$ is called \emph{log-concave} if $a_i^2 \ge a_{i-1}a_{i+1}$ for $i = 1, \ldots, n-1$. A polynomial with nonnegative coefficients is called \emph{log-concave} if its coefficient sequence is log-concave. Log-concavity is invariant under the rescaling $a_i \mapsto a_i s^i$ for any $s > 0$, and every log-concave sequence is unimodal.

\begin{cor}
For every graph $H$, there exists a connected graph $G$ such that $I(G \circ H; x)$ is not log-concave.
\end{cor}

\begin{proof}
By Theorem~\ref{thm_universal}, it remains to consider the case where $H \cong K_p - e$ for some integer $p \ge 2$ and some edge $e$ of $K_p$. In this case, $Q(x) = I(H; x) = 1 + px + x^2$. Set $G_m = (2m K_a) \vee (m K_{3a})$ as in the proof of Theorem~\ref{thm_universal}. As noted above, log-concavity is invariant under the rescaling $a_i \mapsto a_i s^i$ for $s > 0$, and every log-concave sequence is unimodal. Thus, it suffices to choose a positive integer $a$ and a real number $s > 0$ such that $I(G_m \circ H; xs)$ is not unimodal for all sufficiently large $m$.

By Lemma~\ref{lem:simple_formula}, we have
\[
I(G_m \circ H; xs) = A(x)^m + B(x)^m - C(x)^m,
\]
where
\[
A(x) = Q(xs)^{5a-2}\bigl(Q(xs) + axs\bigr)^2, \; B(x) = Q(xs)^{5a-1}\bigl(Q(xs) + 3axs\bigr), \; C(x) = Q(xs)^{5a}.
\]
Hence, our goal is to find a positive integer $a$ and a real number $s > 0$ such that $A(1) = B(1) > C(1) > 0$ and $A'(1) \neq B'(1)$, so that Lemma~\ref{lem:criterion} applies to $A(x)^m + B(x)^m - C(x)^m$.

The condition $A(1) = B(1)$ is equivalent to $\bigl(Q(s) + as\bigr)^2 = Q(s)\bigl(Q(s) + 3as\bigr)$, which simplifies to $Q(s) = as$, or equivalently,
\[
s^2 - (a - p)s + 1 = 0.
\]
Note that when $Q(s) = as > 0$, we also have $A(1) = B(1) = 4\bigl(Q(s)\bigr)^{5a} > \bigl(Q(s)\bigr)^{5a}$. Now assume that $s$ is chosen so that $Q(s) = as$. Then
\[
A(x) - B(x) = axs\, Q(xs)^{5a-2}\bigl(axs - Q(xs)\bigr).
\]
Differentiating with respect to $x$ yields
\[
A'(x) - B'(x) = axs\, Q(xs)^{5a-2}\bigl(as - sQ'(xs)\bigr) + \bigl(axs - Q(xs)\bigr)\bigl[axs\, Q(xs)^{5a-2}\bigr]'.
\]
Evaluating at $x = 1$ and using the assumption that $Q(s) = as$ gives
\[
A'(1) - B'(1) = as\, Q(s)^{5a-2}\bigl(Q(s) - sQ'(s)\bigr) = as\, Q(s)^{5a-2}(1 - s^2),
\]
since $Q(s) = 1 + ps + s^2$ and $Q'(s) = p + 2s$, so $Q(s) - sQ'(s) = (1 + ps + s^2) - s(p + 2s) = 1 - s^2$.

Therefore, it suffices to choose a positive integer $a$ and a real number $s > 0$ such that $s^2 - (a - p)s + 1 = 0$ and $s \neq 1$. For example, taking $a = p + 3$ and $s = \frac{3 - \sqrt{5}}{2}$ gives $s^2 - 3s + 1 = 0$ and $s \neq 1$, so the desired conclusion follows.
\end{proof}

\subsection*{Acknowledgments} The idea of using the join of graphs was taken from recent work \cite{A}.

\end{document}